\documentclass[preprint,12pt]{elsarticle}
\usepackage[T1]{fontenc}
\usepackage{lmodern}
\usepackage{amssymb,mathtools,amsthm}
\usepackage{microtype,enumitem,needspace}
\usepackage[hidelinks]{hyperref}
\newtheorem{theorem}{Theorem}[section]
\newtheorem{proposition}[theorem]{Proposition}
\newtheorem{lemma}[theorem]{Lemma}
\newtheorem{corollary}[theorem]{Corollary}
\newtheorem{maintheorem}{Theorem}

\theoremstyle{definition}
\newtheorem{definition}[theorem]{Definition}
\newtheorem{example}[theorem]{Example}
\newtheorem{question}[theorem]{Question}
\theoremstyle{remark}
\newtheorem{remark}[theorem]{Remark}
\numberwithin{equation}{section}
\newcommand{\N}{\mathbb N}
\newcommand{\up}{\mathord{\uparrow}}
\newcommand{\dn}{\mathord{\downarrow}}
\newcommand{\Sc}{\sigma}
\newcommand{\Alex}{\alpha}
\newcommand{\Sig}{\Sigma}

\newcommand{\omstar}{\omega^{*}}
\newcommand{\DCPOC}{\mathbf{DCPO}_{C}}
\newcommand{\DCPOBot}{\mathbf{DCPO}_{\bot}}
\newcommand{\DCPOCBot}{\mathbf{DCPO}_{C,\bot}}
\newcommand{\RetrC}{\operatorname{Retr}(\DCPOC)}
\setlist[enumerate]{label=\textup{(\arabic*)},leftmargin=*,itemsep=2pt}
\biboptions{sort&compress}
\hypersetup{pdftitle={Scott products and the Jones-Plotkin problem},
 pdfauthor={Xiaoquan Xu},
 pdfsubject={Scott products and Fubini--Tonelli for continuous valuations},
 pdfkeywords={Scott topology, continuous valuation, Fubini theorem, Jones-Plotkin problem, complete test family, probabilistic powerdomain}}
\begin{document}
\begin{frontmatter}
\title{Scott products and the Jones--Plotkin problem}
\author[aff1]{Xiaoquan Xu\corref{cor1}}
\ead{xiqxu2002@163.com}
\cortext[cor1]{Corresponding author.}
\affiliation[aff1]{organization={School of Computer Information Engineering, Nanchang Institute of Technology},
 city={Nanchang},postcode={330044},country={China}}
\begin{abstract}
The Jones--Plotkin problem asks whether iterated integration against continuous subprobability valuations commutes for Scott-continuous integrands on arbitrary dcpos. We give a sufficient condition on the underlying orders. A complete test family is a family of directed subsets whose existing suprema detect every upper set that is not Scott open. We prove that finite products of posets with countable complete test families have the product Scott topology, and extend this equality to arbitrary products when all but finitely many factors have least elements. Let $\DCPOC$ consist of such products of nonempty dcpos. On any two Scott-continuous retracts of objects of $\DCPOC$, every pair of continuous valuations satisfies the Fubini--Tonelli identity for nonnegative extended-real-valued Scott-continuous functions. No bound on total mass or on the integrand is required. In particular, the two Jones--Plotkin pairing maps agree in the subprobability case. The class $\DCPOC$ is closed under finite products, and its retract closure contains every continuous lattice and nonsober dcpos. We also identify limitations of the product criterion: equality for an arbitrary product forces all but finitely many factors to be filtered, while a power of the reverse natural-number chain has the product Scott topology exactly for at most countable index sets.
\end{abstract}
\end{frontmatter}

\section{Introduction}\label{sec:introduction}
Continuous valuations provide a domain-theoretic interpretation of probabilistic choice. In this interpretation, exchanging two independent random draws leads to a Fubini identity: the expected value of a nonnegative observable should be unchanged when the two integrations are performed in the opposite order. Jones and Plotkin raised the corresponding question for their probabilistic powerdomain of evaluations in 1989 \cite[p.~190]{JonesPlotkin}; their evaluations are continuous subprobability valuations. The question is closely connected with commutativity of the valuation monad and with the semantics of probabilistic programming languages \cite{JonesThesis,JiaCommutative,JiaCentral,GoubaultJiaTheron}.

There is a specific topological obstacle to applying the usual valuation-theoretic Fubini theorem. Write $\Sig P=(P,\Sc(P))$ for the Scott space of a poset $P$. The Scott topology on an order product contains the ordinary product topology, but the inclusion can be strict. Consequently, a Scott-continuous map $h:P\times Q\to[0,\infty]$ need not be lower semicontinuous on $\Sig P\times\Sig Q$. The topological Fubini--Tonelli theorem applies to the latter topology \cite{GoubaultJiaTheron}. Establishing
\begin{equation}\label{eq:product-identity}
 \Sc\!\left(\prod_{i\in I}P_i\right)
 =\prod_{i\in I}\Sc(P_i)
\end{equation}
therefore gives an order-theoretic route to Fubini identities for all continuous valuations on the factors.

We obtain such an equality from countable families of tests for Scott openness. A \emph{complete test family} on a poset $P$ is a family $\mathcal D$ of directed subsets, each having a supremum in $P$, such that an upper set $U$ is Scott open exactly when
\[
 \bigvee D\in U\quad\Longrightarrow\quad D\cap U\ne\varnothing
 \qquad(D\in\mathcal D).
\]
Directed subsets are nonempty throughout. Only the family of tests is required to be countable; neither $P$ nor the individual tests need be countable.

Let $\DCPOC$ be the full subcategory of nonempty dcpos whose objects are order isomorphic to products $\prod_{i\in I}P_i$, where each factor has a countable complete test family and all but finitely many factors have least elements. The index set $I$ is arbitrary. Let $\RetrC$ denote the full subcategory consisting of Scott-continuous retracts of these objects. Our main application is the following result; its proof is given in Section~\ref{sec:fubini}.

\begin{maintheorem}[Scott products and Fubini--Tonelli]\label{main:fubini}
The class $\RetrC$ is closed under finite products. For $P,Q\in\RetrC$,
\[
 \Sc(P\times Q)=\Sc(P)\times\Sc(Q).
\]
For every continuous valuation $\mu$ on $\Sig P$, every continuous valuation $\nu$ on $\Sig Q$, and every Scott-continuous $h:P\times Q\to[0,\infty]$,
\begin{equation}\label{eq:intro-fubini}
 \int_P\!\left(\int_Q h(p,q)\,d\nu(q)\right)d\mu(p)
 =
 \int_Q\!\left(\int_P h(p,q)\,d\mu(p)\right)d\nu(q).
\end{equation}
The valuations may have infinite total mass, and the integrals may be infinite. For any finite family of objects of $\RetrC$, iterated integration of a nonnegative extended-real-valued Scott-continuous function against continuous valuations is independent of the order of integration.
\end{maintheorem}

Taking characteristic functions of Scott-open subsets of $P\times Q$ in \eqref{eq:intro-fubini} shows, in particular, that the two Jones--Plotkin pairing maps agree for continuous subprobability valuations whenever both underlying dcpos belong to this class. This is a partial affirmative answer to the Jones--Plotkin Fubini problem, expressed as a condition on the underlying orders. The valuations need not be obtained from the chosen product representations. The category $\DCPOC$ contains nonsober dcpos, as witnessed by Johnstone's dcpo (Example~\ref{ex:Johnstone-CCTF}), and $\RetrC$ contains every continuous lattice (Proposition~\ref{prop:DCPOC-continuous-lattices}). The Fubini conclusions for continuous dcpos and for Johnstone's example are already covered by earlier valuation-theoretic results \cite{JonesThesis,JiaCommutative,GoubaultJia,GoubaultJiaTheron}; their role here is to illustrate the scope of the order criterion.

The product theorem underlying this application is valid for arbitrary posets, where only existing directed suprema are used.

\begin{maintheorem}[Countable test families]\label{main:products}
Let $(P_i)_{i\in I}$ be a family of nonempty posets, each admitting a countable complete test family. If all but finitely many $P_i$ have least elements, then \eqref{eq:product-identity} holds. In particular, it holds for every finite family of such posets.
\end{maintheorem}

The finite part of this theorem extends the binary dcpo criterion of Xu and Ji \cite[Proposition~4.1]{XuJi}. Its proof uses simultaneous finite selections in Scott-open sections. A separate finite-coordinate argument is needed because the countable-test property itself is not preserved by binary products: for an antichain $A$, the minimum number of tests on $A\times(\omega+1)$ is $|A|$, although both factors have finite complete test families (Proposition~\ref{prop:fibre-tests}). For a continuous dcpo, we also compute the minimum number of tests exactly as the number of noncompact elements (Proposition~\ref{prop:continuous-test-cardinality}).

Miao, Xi, Li and Zhao proved a binary product criterion using countably many nonprincipal ideals \cite{MiaoXiLiZhao}. Lawson and Xu developed related countability criteria through presentations by locally compact subspaces \cite{LawsonXu}. Our ideal-countability corollary counts only nonprincipal ideals whose suprema exist, recovers the product identities in \cite[Corollaries~4.17 and~4.20]{LawsonXu}, and extends them to finite families of posets. For the passage to arbitrary products, we use the finite-support method of \cite[Proposition~7.2]{XuDomains} and \cite[Section~5]{XuJi}, stating and proving its general-poset form.

Least elements cannot be removed from the infinite-product statement without replacement. We prove that \eqref{eq:product-identity} forces all but finitely many factors to be filtered. For countable families with Alexandrov Scott topologies, this condition is also sufficient. The reverse natural-number chain $\omstar=(\N,\geq)$ gives a sharp distinction:
\begin{equation}\label{eq:omega-main}
 \begin{aligned}
 \Sc\bigl((\omstar)^I\bigr)=\prod_{i\in I}\Sc(\omstar)
 &\quad\Longleftrightarrow\quad |I|\leq\aleph_0,\\
 (\omstar)^I\in\DCPOC
 &\quad\Longleftrightarrow\quad |I|<\aleph_0.
 \end{aligned}
\end{equation}
Thus our product class is a sufficient class for Scott-product equality, rather than an exact characterization of all pairs or families for which equality holds.

We also examine the categorical structure of $\DCPOC$. Its pointed objects form a full subcategory closed under arbitrary products, and the Scott-space functor preserves these products. The category has useful closure properties, but several limits, colimits and function-space constructions fail. In particular, the continuous subprobability valuation functor does not restrict to $\DCPOC$, since its value at a one-point dcpo is $[0,1]\notin\DCPOC$. These results separate the objectwise Fubini criterion from the stronger requirements for a commutative valuation monad. Similarly, centrality of one valuation requires a Fubini identity against valuations on every dcpo \cite{JiaCentral}; Theorem~\ref{main:fubini} concerns pairs within the specified class.

Section~\ref{sec:preliminaries} fixes notation and records the basic test-family facts. Section~\ref{sec:product-criteria} proves the Scott-product criteria and counts test families. Section~\ref{sec:fubini} establishes the product and retract classes and their Fubini--Tonelli theorem. Section~\ref{sec:infinite-products} treats infinite-product obstructions and the sharp powers of $\omstar$. Section~\ref{sec:DCPOC-properties} studies the categorical structure, and Section~\ref{sec:concluding} presents further questions.

\section{Posets and complete test families}\label{sec:preliminaries}
All posets are nonempty unless explicitly stated otherwise. Countable sets may be finite, and $\N=\{0,1,2,\ldots\}$. We write $\mathbb Q$ for the set of rational numbers. The product over the empty index set is the one-point poset. Products are ordered coordinatewise. For $A\subseteq P$, write
\[
 \begin{aligned}
 \up A&=\{x\in P:a\leq x\text{ for some }a\in A\},\\
 \dn A&=\{x\in P:x\leq a\text{ for some }a\in A\}.
 \end{aligned}
\]
We abbreviate $\up\{x\}$ and $\dn\{x\}$ to $\up x$ and $\dn x$.

A subset $D$ of a poset is \emph{directed} if it is nonempty and every pair of its elements has an upper bound in $D$. A dcpo is a poset in which every directed subset has a supremum. A set $U\subseteq P$ is \emph{Scott open} if it is upper and, whenever a directed $D\subseteq P$ has a supremum in $U$, one has $D\cap U\neq\varnothing$. Scott-closed sets are exactly the lower sets closed under all directed suprema that exist in the ambient poset. We refer to \cite{Gierz} for background.

For $x,y\in P$, write $x\ll y$ if, whenever a directed subset $D\subseteq P$ has a supremum and $y\leq\bigvee D$, there is $d\in D$ with $x\leq d$. An element $x$ is \emph{compact} if $x\ll x$.

Recall that a dcpo $P$ is \emph{continuous} if, for every $x\in P$, the set
\[
 \mathord{\Downarrow}x=\{y\in P:y\ll x\}
\]
is directed and has supremum $x$. It is \emph{algebraic} if, for every $x\in P$, the compact elements below $x$ form a directed set with supremum $x$. Every algebraic dcpo is continuous; see \cite{Gierz}.

The \emph{Alexandrov upper topology} $\Alex(P)$ consists of all upper subsets of $P$. A poset $P$ is \emph{filtered} if every pair of its elements has a common lower bound in $P$, or equivalently, if $P^{\mathrm{op}}$ is directed. Equivalently, every nonempty finite subset has a common lower bound. A least element implies filteredness, but the converse fails.

\begin{lemma}\label{lem:coordinate-suprema}
Let $P=\prod_{i\in I}P_i$ and let $D\subseteq P$ be directed. A point $s\in P$ is the supremum of $D$ if and only if $s_i=\bigvee\pi_i(D)$ for every $i\in I$. In particular, all coordinate projections and all maps obtained by fixing some coordinates preserve existing directed suprema and are Scott continuous.
\end{lemma}
\begin{proof}
Suppose $s=\bigvee D$. Each $s_i$ is an upper bound of $\pi_i(D)$. If $b_i$ is another such upper bound, replace the $i$th coordinate of $s$ by $b_i$. The resulting point is an upper bound of $D$, so $s_i\leq b_i$. Thus $s_i=\bigvee\pi_i(D)$. The converse follows immediately by comparing coordinates.

A projection therefore preserves every directed supremum that exists in its domain. A map inserting fixed coordinates also preserves such suprema, since directed sets are nonempty and a constant coordinate has its constant value as supremum. Each map is monotone. The inverse image of a Scott-open set under a monotone map preserving existing directed suprema is upper and inaccessible by existing directed suprema, hence Scott open.
\end{proof}

It follows that
\begin{equation}\label{eq:always-inclusion}
 \prod_{i\in I}\Sc(P_i)
 \subseteq\Sc\!\left(\prod_{i\in I}P_i\right)
\end{equation}
for every family of posets. Fixing all but one coordinate of a Scott-open set also gives a Scott-open section.

\begin{definition}\label{def:complete-tests}
A \emph{complete test family} on a poset $P$ is a family $\mathcal D$ of directed subsets of $P$, each having a supremum in $P$, such that for every upper set $U\subseteq P$,
\begin{equation}\label{eq:test-completeness}
 U\in\Sc(P)
 ~\Longleftrightarrow~
 \bigl[\,\bigvee D\in U\Longrightarrow D\cap U\neq\varnothing
       \text{ for every }D\in\mathcal D\,\bigr].
\end{equation}
\end{definition}

This is the definition of a family complete for Scott openness used in \cite[Section~4]{XuJi}, with the existence of each test supremum stated explicitly for general posets. Every poset has a complete test family, namely all of its directed subsets with existing suprema. A test containing its supremum imposes no condition on an upper set and may be omitted.

\begin{lemma}\label{lem:empty-tests}
For a poset $P$, the following are equivalent:
\begin{enumerate}
\item The empty family is a complete test family on $P$.
\item $\Sc(P)=\Alex(P)$.
\item Every directed subset of $P$ whose supremum exists contains that supremum.
\item Every element of $P$ is compact.
\end{enumerate}
\end{lemma}
\begin{proof}
The equivalence of (1) and (2) is immediate. If (2) holds and $s=\bigvee D$ exists, then $\up s$ is Scott open. Hence some $d\in D$ satisfies $s\leq d$, and therefore $d=s$. Conversely, if (3) holds, every upper set is inaccessible by all existing directed suprema.

If (3) holds and a directed set $D$ has a supremum above $x$, then $\bigvee D\in D$, so $x$ is compact. Conversely, under (4), compactness of $s=\bigvee D$ gives $d\in D$ with $s\leq d$, whence $d=s$. Thus (3) and (4) are equivalent.
\end{proof}

A poset is \emph{Noetherian} if it satisfies the ascending chain condition; equivalently, every directed subset has a greatest element (see \cite[p.~10]{LawsonXu}). By Lemma~\ref{lem:empty-tests}, a poset is Noetherian if and only if it is a dcpo satisfying any of the equivalent conditions in that lemma.

Every finite poset is Noetherian. So is the reverse natural-number chain $\omstar=(\N,\geq)$: every nonempty subset has a greatest element in the reverse order, namely its usual numerical minimum. Thus $\omstar$ is a dcpo with $\sigma (\omstar)=\alpha (\omstar)$, although it has no least element.

\begin{lemma}\label{lem:finite-restriction}
If a family of nonempty posets satisfies \eqref{eq:product-identity}, then every subfamily does as well.
\end{lemma}
\begin{proof}
Fix $J\subseteq I$ and choose fixed coordinates in $I\setminus J$. Write $P_J=\prod_{i\in J}P_i$. Let $\pi_J:P\to P_J$ be the projection and let $e_J:P_J\to P$ insert the fixed coordinates. If $U\in\Sc(P_J)$, then $\pi_J^{-1}(U)\in\Sc(P)$ by Lemma~\ref{lem:coordinate-suprema}. Under the assumed equality, this inverse image is open in the ordinary product topology. The map $e_J$ is continuous for the ordinary product topologies, so
\[
 U=e_J^{-1}\bigl(\pi_J^{-1}(U)\bigr)
\]
is open in $\prod_{i\in J}\Sc(P_i)$. The other inclusion is \eqref{eq:always-inclusion}.
\end{proof}

We record three further facts about complete test families.

\begin{lemma}\label{lem:test-suprema}
Let $\mathcal D$ be a complete test family on a poset $P$. If $x$ is the supremum of a directed subset of $P$ which does not contain $x$, then $x=\bigvee D$ for some $D\in\mathcal D$.
\end{lemma}
\begin{proof}
The set
\[
 U_x=P\setminus(\dn x\setminus\{x\})
\]
is upper and is not Scott open. Completeness therefore gives $D\in\mathcal D$ such that $D\cap U_x=\varnothing$ and $\bigvee D\in U_x$. Since $D\subseteq\dn x\setminus\{x\}$, one has $\bigvee D\leq x$, and hence $\bigvee D=x$.
\end{proof}

For maps between posets, Scott continuity is equivalent to monotonicity and preservation of all existing directed suprema. In particular, if such a supremum exists in the domain, its image is the supremum of the image directed set. The forward implication follows by applying continuity to the Scott-closed principal ideals of the codomain; the reverse implication follows directly from the definition of Scott openness.

\begin{lemma}\label{lem:test-retracts}
Let $P$ and $Q$ be posets, and let $i:Q\to P$ and $r:P\to Q$ be Scott-continuous maps such that $ri=\mathrm{id}_Q$. If $\mathcal D$ is a complete test family on $P$, then
\[
 \{r(D):D\in\mathcal D\}
\]
is a complete test family on $Q$. In particular, the existence of a countable complete test family is preserved under Scott-continuous retracts.
\end{lemma}
\begin{proof}
For each $D\in\mathcal D$, the set $r(D)$ is directed and has supremum $r(\bigvee D)$. Let $U\subseteq Q$ be upper but not Scott open. The upper set $r^{-1}(U)$ is not Scott open in $P$: otherwise $U=i^{-1}(r^{-1}(U))$ would be Scott open in $Q$. Hence some $D\in\mathcal D$ satisfies
\[
 \bigvee D\in r^{-1}(U),~ D\cap r^{-1}(U)=\varnothing.
\]
Its image $r(D)$ detects the failure of Scott openness of $U$.
\end{proof}

\begin{samepage}
\begin{lemma}\label{lem:test-closed}
Let $A$ be a nonempty Scott-closed subset of a dcpo $P$. Then $A$, with the induced order, is a dcpo whose directed suprema agree with those in $P$. If $\mathcal D$ is a complete test family on $P$, then
\[
 \{D\in\mathcal D:D\subseteq A\}
\]
is a complete test family on $A$. In particular, the existence of a countable complete test family is preserved by nonempty Scott-closed subdcpos.
\end{lemma}
\end{samepage}
\begin{proof}
The first assertion follows from closure under directed suprema. Let $U\subseteq A$ be upper in $A$ but not Scott open. Since $A$ is lower, the set
\[
 V=U\cup(P\setminus A)
\]
is upper in $P$. A directed set witnessing that $U$ is not Scott open in $A$ also witnesses that $V$ is not Scott open in $P$. Choose $D\in\mathcal D$ with $\bigvee D\in V$ and $D\cap V=\varnothing$. Then $D\subseteq A\setminus U$, and Scott closedness gives $\bigvee D\in A$. Thus $\bigvee D\in U$, so this same test detects the failure of Scott openness in $A$.
\end{proof}

\section{Scott-product criteria}\label{sec:product-criteria}
\subsection{Finite products}
The following theorem extends the binary dcpo criterion in \cite[Proposition~4.1]{XuJi}. We give the simultaneous finite-coordinate proof because a finite product need not inherit a countable complete test family from its factors.

\begin{theorem}\label{thm:finite-product}
Let $P_1,\ldots,P_m$ be posets, each admitting a countable complete test family. Then
\begin{equation}\label{eq:finite-product}
 \Sc(P_1\times\cdots\times P_m)
 =\Sc(P_1)\times\cdots\times\Sc(P_m).
\end{equation}
\end{theorem}
\begin{proof}
The empty product is immediate, so suppose $m\geq1$. For each $i$, let $\mathcal D_i$ be a countable complete test family on $P_i$. Fix
\[
 x=(x_1,\ldots,x_m)\in W\in\Sc(P_1\times\cdots\times P_m).
\]
Start with $F_i=\{x_i\}$ for each $i$. We shall enlarge these finite sets without removing points and maintain
\begin{equation}\label{eq:finite-grid}
 \prod_{i=1}^{m}F_i\subseteq W.
\end{equation}

The collection of labelled tests $(i,D)$, with $D\in\mathcal D_i$, is countable. Choose a schedule of finite rounds in which each labelled test is processed arbitrarily late. For an infinite collection, one may enumerate it and process its first $n+1$ members at round $n$; a finite collection is processed in full at each round. If there are no tests, no selections are needed.

Suppose the current test is $D\in\mathcal D_i$, with supremum $s$. If $s\notin\up F_i$, do nothing. Otherwise, for every tuple
\[
 a_{-i}\in\prod_{j\neq i}F_j
\]
one has $(s,a_{-i})\in W$, by \eqref{eq:finite-grid} and upperness. The corresponding section of $W$ is Scott open by Lemma~\ref{lem:coordinate-suprema}. Hence there is $d_{a_{-i}}\in D$ such that $(d_{a_{-i}},a_{-i})\in W$. Only finitely many tuples $a_{-i}$ occur. Directedness gives a single $d\in D$ above all their selected witnesses. Replace $F_i$ by $F_i\cup\{d\}$. Upperness of $W$ shows that \eqref{eq:finite-grid} is preserved.

Let $F_i^{(n)}$ denote the cumulative finite set after round $n$, and put
\begin{equation}\label{eq:final-open-sets}
 U_i=\up\bigcup_{n\in\N}F_i^{(n)}.
\end{equation}
If $D\in\mathcal D_i$ and $\bigvee D\in U_i$, then $\bigvee D$ lies above a point selected at a finite stage. At a later visit to $D$, the procedure inserts a member of $D$ into $U_i$. Thus $U_i$ passes every test in $\mathcal D_i$, and Definition~\ref{def:complete-tests} gives $U_i\in\Sc(P_i)$.

For any $u=(u_i)\in\prod_iU_i$, choose $a_i\leq u_i$ from one of the finite sets $F_i^{(n_i)}$. There are only finitely many coordinates, so all the $a_i$ occur together in some round. Equation~\eqref{eq:finite-grid} and upperness give $u\in W$. Consequently,
\[
 x\in\prod_{i=1}^{m}U_i\subseteq W.
\]
Every Scott-open set is therefore product-open, and the reverse inclusion follows from \eqref{eq:always-inclusion}.
\end{proof}

An \emph{ideal} of a poset $P$ is a directed lower subset. It is \emph{principal} if it has the form $\dn x$ for some $x\in P$. Write
\[
 \operatorname{Id}^{\vee}_{\neg p}(P)
 =\{J\subseteq P:J\text{ is a nonprincipal ideal and }\bigvee_P J\text{ exists}\}.
\]

\begin{corollary}\label{cor:countable-ideals}
Let $P_1,\ldots,P_m$ be posets such that $\operatorname{Id}^{\vee}_{\neg p}(P_i)$ is countable for every $i$. Then
\[
 \Sc(P_1\times\cdots\times P_m)
 =\Sc(P_1)\times\cdots\times\Sc(P_m).
\]
\end{corollary}
\begin{proof}
For every poset $P$, the family $\operatorname{Id}^{\vee}_{\neg p}(P)$ is complete for Scott openness. To see this, let $U\subseteq P$ be an upper set which is not Scott open. Choose a directed subset $D\subseteq P$ such that $s=\bigvee_P D\in U$ and $D\cap U=\varnothing$. Then $J=\dn D$ is an ideal, $\bigvee_P J=s$, and $J\cap U=\varnothing$ by upperness of $U$. Moreover, $J$ is nonprincipal: if $J=\dn p$, then $p\in\dn D$ yields $d\in D$ with $p\leq d\leq p$, whence $p=d=s\in D$, a contradiction. Thus $J\in\operatorname{Id}^{\vee}_{\neg p}(P)$ detects the failure of Scott openness. The converse follows from the definition of Scott openness.

For each $P_i$, this complete test family is countable by hypothesis. Theorem~\ref{thm:finite-product} now gives the result.
\end{proof}

Condition~(i) of \cite[Theorem~4.15]{LawsonXu} is precisely the countability of $\operatorname{Id}^{\vee}_{\neg p}(P)$. Thus that condition alone gives a countable complete test family; conditions~(ii) and~(iii) are not needed for this conclusion. In particular, every $c$-poset in the sense of \cite[Definition~4.16]{LawsonXu} satisfies the hypothesis of Corollary~\ref{cor:countable-ideals}. This recovers the Scott-product identities in \cite[Corollaries~4.17 and~4.20]{LawsonXu}. For the identity in the latter result, the underlying posets need not be countable.

Since $\operatorname{Id}^{\vee}_{\neg p}(P)$ is a subfamily of all nonprincipal ideals, Corollary~\ref{cor:countable-ideals} also yields the binary Scott-product theorem of Miao, Xi, Li and Zhao \cite{MiaoXiLiZhao}, and extends it to finite families. For arbitrary posets, only the nonprincipal ideals whose suprema exist need to be counted.

\begin{remark}\label{rem:finite-scope}
The countability assumption concerns the families $\mathcal D_i$, not the cardinalities of $P_i$ or of the directed sets in those families. The proof uses only the suprema of the selected tests. It requires no directed completeness, least elements, binary meets or binary joins.
\end{remark}

\subsection{The size of complete test families}
The next proposition quantifies the failure of the test-family condition to be preserved by products. Here $\omega+1=\N\cup\{\omega\}$ has its usual chain order.

\begin{proposition}\label{prop:fibre-tests}
Let $A$ be a nonempty antichain. The least possible cardinality of a complete test family on $A\times(\omega+1)$ is $|A|$. Both factors have finite complete test families, and
\[
 \Sc\bigl(A\times(\omega+1)\bigr)
 =\Sc(A)\times\Sc(\omega+1).
\]
\end{proposition}
\begin{proof}
The empty family is complete on $A$. On $\omega+1$, the family consisting of the single directed set $\N$ is complete: the only obstruction for an upper set is to contain $\omega$ while containing no natural number. Thus the topology equality follows from Theorem~\ref{thm:finite-product}.

Every directed subset of $A\times(\omega+1)$ lies in a single fibre $\{a\}\times(\omega+1)$. For each $a\in A$, put
\[
 D_a=\{(a,n):n\in\N\}.
\]
The family $\{D_a:a\in A\}$ is complete. Indeed, if an upper set is not Scott open, a witnessing directed set lies in one fibre. Its supremum cannot be a finite point without being attained, so the failure is detected by $D_a$ in that fibre. This gives a complete family of cardinality $|A|$.

Conversely, let $\mathcal D$ be any complete test family. For each $a\in A$, the upper set
\[
 U_a=\{(a,\omega)\}
\]
is not Scott open. Hence some test $D\in\mathcal D$ has supremum $(a,\omega)$ and misses $U_a$. Such a test must lie in the $a$-fibre. A single test cannot serve two different fibres, so $|\mathcal D|\geq|A|$.
\end{proof}

For uncountable $A$, Proposition~\ref{prop:fibre-tests} shows that countable complete test families are not preserved by binary products. It also explains why Theorem~\ref{thm:finite-product} was proved directly rather than by assuming that an intermediate product satisfies the original test-family hypothesis.

For continuous dcpos, Lemma~\ref{lem:test-suprema} gives an exact count.

\begin{proposition}\label{prop:continuous-test-cardinality}
For a continuous dcpo $P$, the least possible cardinality of a complete test family is the cardinality of the set
\[
 N(P)=\{x\in P:x\not\ll x\}
\]
of noncompact elements. In particular, $P$ admits a countable complete test family if and only if $N(P)$ is countable.
\end{proposition}
\begin{proof}
If $x\in N(P)$, then $x=\bigvee\mathord{\Downarrow}x$ and $x\notin\mathord{\Downarrow}x$. Lemma~\ref{lem:test-suprema} shows that the suprema of the members of any complete test family must include all of $N(P)$. This gives the lower bound.

For the reverse inequality, take
\[
 \mathcal D=\{\mathord{\Downarrow}x:x\in N(P)\}.
\]
Suppose an upper set $U$ passes every test in $\mathcal D$, and let $E\subseteq P$ be directed with $s=\bigvee E\in U$. If $s$ is compact, then $s\in E$. Otherwise, the test $\mathord{\Downarrow}s$ gives $y\ll s$ with $y\in U$. The definition of $\ll$ yields $e\in E$ with $y\leq e$, and upperness gives $e\in U$. Thus $U$ is Scott open, and $\mathcal D$ is complete.
\end{proof}

\subsection{Finite support in arbitrary products}
The following is the general-poset form of \cite[Proposition~7.2]{XuDomains}. The proof is the finite-support argument used there and in \cite[Section~5]{XuJi}, with all suprema verified explicitly.

\begin{proposition}\label{prop:finite-support}
Let $(P_i)_{i\in I}$ be a family of nonempty posets. Suppose that all but finitely many $P_i$ have least elements. Then the following are equivalent:
\begin{enumerate}
\item $\Sc(\prod_{i\in I}P_i)=\prod_{i\in I}\Sc(P_i)$.
\item $\Sc(\prod_{i\in F}P_i)=\prod_{i\in F}\Sc(P_i)$ for every finite $F\subseteq I$.
\end{enumerate}
\end{proposition}
\begin{proof}
The implication (1) $\Rightarrow$ (2) is Lemma~\ref{lem:finite-restriction}. For the converse, let $E\subseteq I$ be finite and contain every index of a factor without a least element. Denote the least element of $P_i$ by $\bot_i$ for $i\notin E$.

For $x\in P=\prod_iP_i$ and a finite set $F$ containing $E$, define
\begin{equation}\label{eq:finite-truncation}
 x_i^F=
 \begin{cases}
 x_i,&i\in F,\\
 \bot_i,&i\notin F.
 \end{cases}
\end{equation}
The family of such $x^F$, ordered by inclusion of $F$, is directed and has supremum $x$. Each coordinate eventually equals $x_i$, and all its earlier values are below $x_i$. No directed completeness is needed for this particular supremum to exist.

Let $P_F=\prod_{i\in F}P_i$, let $\pi_F:P\to P_F$ be the projection, and let $e_F:P_F\to P$ insert the least elements outside $F$. By Lemma~\ref{lem:coordinate-suprema}, $e_F$ is Scott continuous. For every $W\in\Sc(P)$,
\begin{equation}\label{eq:cylinder-union}
 W=
 \bigcup_{\substack{F\subseteq I\text{ finite}\\E\subseteq F}}
 \pi_F^{-1}\bigl(e_F^{-1}(W)\bigr).
\end{equation}
If $x\in W$, Scott openness and $x=\bigvee_Fx^F$ give $x^F\in W$ for some $F$. Conversely, $e_F\pi_F(x)=x^F\in W$ implies $x\in W$ because $x^F\leq x$. This proves \eqref{eq:cylinder-union}.

By (2), the Scott-open set $e_F^{-1}(W)$ is open in the finite product topology. Each term on the right of \eqref{eq:cylinder-union} is therefore product-open. This proves (1), using \eqref{eq:always-inclusion} for the opposite inclusion.
\end{proof}

\begin{samepage}
\begin{corollary}\label{cor:countable-tests-arbitrary}
Let $(P_i)_{i\in I}$ be any family of nonempty posets, each admitting a countable complete test family. If all but finitely many factors have least elements, then
\[
 \Sc\!\left(\prod_{i\in I}P_i\right)=\prod_{i\in I}\Sc(P_i).
\]
\end{corollary}
\begin{proof}
Apply Theorem~\ref{thm:finite-product} to every finite subfamily and then use Proposition~\ref{prop:finite-support}.
\end{proof}
\end{samepage}

This proves Theorem~\ref{main:products}.

\section{Fubini's theorem and the Jones--Plotkin problem}\label{sec:fubini}
We first construct a class of dcpos with compatible Scott products and show that finite-product compatibility survives Scott-continuous retractions. We then apply the topological Fubini--Tonelli theorem to all continuous valuations on this retract class.

\subsection{A product class of dcpos}
\begin{definition}\label{def:DCPOC}
Let $\DCPOC$ be the full subcategory of $\mathbf{DCPO}$ whose objects are the dcpos order isomorphic to a product
\[
 P\cong\prod_{i\in I}P_i,
\]
where each $P_i$ is a nonempty dcpo admitting a countable complete test family and all but finitely many $P_i$ have least elements.
\end{definition}

Here $\mathbf{DCPO}$ denotes the category of nonempty dcpos and Scott-continuous maps, equivalently monotone maps preserving directed suprema. The subcategory is understood to be closed under order isomorphisms. No countability restriction is imposed on the index set $I$. Every dcpo admitting a countable complete test family belongs to $\DCPOC$ by taking a one-factor product. The inclusion is strict: if $A$ is an uncountable antichain, then $A\times(\omega+1)$ belongs to $\DCPOC$, but Proposition~\ref{prop:fibre-tests} shows that it has no countable complete test family.

A dcpo is \emph{pointed} if it has a least element. Let $\DCPOBot$ denote the full subcategory of $\mathbf{DCPO}$ consisting of all pointed dcpos, and put
\[
 \DCPOCBot=\DCPOC\cap\DCPOBot.
\]
Both are full subcategories: their morphisms are all Scott-continuous maps, not only those preserving least elements. An object belongs to $\DCPOCBot$ if and only if it is order isomorphic to a product of pointed dcpos, each admitting a countable complete test family. Indeed, if a nonempty product has a least element, every coordinate of that element is least in its factor; the converse is immediate.

\begin{proposition}\label{prop:DCPOC-products}
Let $(P_j)_{j\in J}$ be a family of objects of $\DCPOC$. If all but finitely many $P_j$ are pointed, then $\prod_{j\in J}P_j$ belongs to $\DCPOC$ and
\begin{equation}\label{eq:DCPOC-products}
 \Sc\!\left(\prod_{j\in J}P_j\right)
 =\prod_{j\in J}\Sc(P_j).
\end{equation}
In particular, $\DCPOC$ is closed under finite products and under arbitrary products of its pointed objects. The full subcategory $\DCPOCBot$ is closed under arbitrary products in $\mathbf{DCPO}$, and its Scott-space functor preserves all such products.
\end{proposition}
\begin{proof}
Choose representations
\[
 P_j\cong\prod_{i\in I_j}P_{j,i}
 ~(j\in J)
\]
as in Definition~\ref{def:DCPOC}. A nonempty product has a least element only if every factor has a least element: each coordinate of the least element is below every element of the corresponding factor. Thus every $P_{j,i}$ is pointed whenever $P_j$ is pointed. Since only finitely many $P_j$ are not pointed, and each of their representing families has only finitely many factors without least elements, the combined family
\[
 (P_{j,i})_{(j,i)\in K},
 ~
 K=\bigcup_{j\in J}(\{j\}\times I_j),
\]
has only finitely many factors without least elements. The canonical order isomorphism
\[
 \prod_{j\in J}P_j
 \cong\prod_{(j,i)\in K}P_{j,i}
\]
therefore proves membership in $\DCPOC$. Apply Corollary~\ref{cor:countable-tests-arbitrary} to each representing family and to the combined family. Regrouping the ordinary product topologies gives
\[
 \Sc\!\left(\prod_{j\in J}P_j\right)
 =\prod_{(j,i)\in K}\Sc(P_{j,i})
 =\prod_{j\in J}\Sc(P_j),
\]
as required. If every $P_j$ is pointed, the tuple of least elements is least in the product, which gives the assertions about $\DCPOCBot$.
\end{proof}

\subsection{Passage to retracts}
\begin{definition}\label{def:DCPOC-retract-closure}
Let $\RetrC$ be the full subcategory of $\mathbf{DCPO}$ consisting of the Scott-continuous retracts of objects of $\DCPOC$.
\end{definition}

Retractions compose, so $\RetrC$ is closed under Scott-continuous retracts. It strictly contains $\DCPOC$ by Proposition~\ref{prop:DCPOC-retract-counterexample}.

\begin{proposition}\label{prop:DCPOC-retract-products}
The category $\RetrC$ is closed under finite products in $\mathbf{DCPO}$. For every finite family $P_1,\ldots,P_m$ of its objects,
\begin{equation}\label{eq:DCPOC-retract-products}
 \Sc\!\left(\prod_{i=1}^{m}P_i\right)
 =\prod_{i=1}^{m}\Sc(P_i).
\end{equation}
\end{proposition}
\begin{proof}
The empty product is immediate. For each $i$, choose an object $A_i\in\DCPOC$ and Scott-continuous maps
\[
 e_i:P_i\to A_i,~ r_i:A_i\to P_i,
 ~ r_ie_i=\operatorname{id}_{P_i}.
\]
The product maps $e=\prod_i e_i$ and $r=\prod_i r_i$ are Scott continuous, by coordinatewise directed suprema, and satisfy $re=\operatorname{id}_{\prod_iP_i}$. Proposition~\ref{prop:DCPOC-products} gives $\prod_iA_i\in\DCPOC$, proving closure under finite products.

Let $U\in\Sc(\prod_iP_i)$. The set $r^{-1}(U)$ is Scott open in $\prod_iA_i$ and hence open in $\prod_i\Sc(A_i)$ by Proposition~\ref{prop:DCPOC-products}. The map
\[
 e:\prod_i\Sig P_i\longrightarrow\prod_i\Sig A_i
\]
is continuous for the ordinary product topologies. Consequently,
\[
 U=e^{-1}\bigl(r^{-1}(U)\bigr)
\]
is open in $\prod_i\Sc(P_i)$. The opposite inclusion is \eqref{eq:always-inclusion}, proving \eqref{eq:DCPOC-retract-products}.
\end{proof}

\begin{lemma}\label{lem:DCPOC-chains}
A nonempty dcpo that is a chain belongs to $\DCPOC$ if and only if it admits a countable complete test family.
\end{lemma}
\begin{proof}
The reverse implication follows from the one-factor representation. For the forward implication, suppose that a chain is order isomorphic to a product as in Definition~\ref{def:DCPOC}. Fixing all other coordinates shows that each factor is a chain. If two factors were non-singleton, choosing two distinct elements in each would give two incomparable points in the product. Hence at most one factor is non-singleton. The product is therefore a singleton or is order isomorphic to its unique non-singleton factor, and in either case it has a countable complete test family.
\end{proof}

\begin{proposition}\label{prop:DCPOC-retract-counterexample}
The usual chain $I=[0,1]$ does not belong to $\DCPOC$, but it is a Scott-continuous retract of a member of $\DCPOC$. In particular, $\DCPOCBot$ is a proper full subcategory of $\DCPOBot$.
\end{proposition}
\begin{proof}
For each $x\in(0,1]$, the upper set $[x,1]$ is not Scott open, as witnessed by the directed set $[0,x)$. A test $D$ detecting this failure must satisfy $D\subseteq[0,x)$ and $\sup D\in[x,1]$, and hence $\sup D=x$. Distinct values of $x$ require distinct tests. Thus $I$ has no countable complete test family, and Lemma~\ref{lem:DCPOC-chains} gives $I\notin\DCPOC$.

Put $T=\mathbb Q\cap(0,1)$ and $B=\mathcal P(T)$, ordered by inclusion. Since $B\cong 2^T$, where $2=\{0<1\}$ has a least element and an empty complete test family, $B\in\DCPOC$. Define
\begin{equation}\label{eq:interval-retraction}
 \begin{aligned}
 e:I&\longrightarrow B,
 &e(x)&=\{q\in T:q<x\},\\
 r:B&\longrightarrow I,
 &r(A)&=\sup(A\cup\{0\}).
 \end{aligned}
\end{equation}
Both maps are monotone. The map $r$ sends unions to suprema. For every directed $D\subseteq I$,
\[
 e(\sup D)=\bigcup_{d\in D}e(d),
\]
because $q<\sup D$ if and only if $q<d$ for some $d\in D$. Thus both maps are Scott continuous. Density of $T$ gives $re=\operatorname{id}_I$, including at the endpoints.
\end{proof}

The classical representation of continuous lattices as retracts of powerset lattices gives the following consequence; we include the retraction explicitly.

\begin{proposition}\label{prop:DCPOC-continuous-lattices}
Every continuous lattice belongs to $\RetrC$.
\end{proposition}
\begin{proof}
Let $L$ be a continuous lattice. The powerset dcpo $\mathcal P(L)\cong2^L$ belongs to $\DCPOC$. Define
\[
 \begin{aligned}
 a:L&\longrightarrow\mathcal P(L),
 &a(x)&=\{y\in L:y\ll x\},\\
 b:\mathcal P(L)&\longrightarrow L,
 &b(A)&=\bigvee A.
 \end{aligned}
\]
The map $b$ is Scott continuous because it sends unions to joins, with $\bigvee\varnothing$ equal to the least element of $L$.

For a directed set $D\subseteq L$, interpolation of the way-below relation in a continuous dcpo gives
\[
 a(\sup D)=\bigcup_{d\in D}a(d).
\]
Indeed, if $y\ll\sup D$, choose $z$ with $y\ll z\ll\sup D$. Some $d\in D$ satisfies $z\leq d$, and then $y\ll d$. The reverse inclusion follows from monotonicity of the second argument of $\ll$. Thus $a$ is Scott continuous. We use here the standard interpolation property of continuous dcpos; see \cite{Gierz}.

Finally, continuity of $L$ gives
\[
 ba(x)=\bigvee\{y\in L:y\ll x\}=x.
\]
Thus $L$ is a Scott-continuous retract of $\mathcal P(L)$ and belongs to $\RetrC$.
\end{proof}

\subsection{Continuous valuations and Fubini--Tonelli}
Let $\mathcal O(X)$ denote the lattice of open subsets of a topological space $X$, ordered by inclusion. A \emph{continuous valuation} on $X$ is a Scott-continuous map $\mu:\mathcal O(X)\to[0,\infty]$ satisfying strictness and modularity:
\[
 \mu(\varnothing)=0,
 \qquad
 \mu(U)+\mu(V)=\mu(U\cup V)+\mu(U\cap V).
\]
It is a \emph{subprobability valuation} if $\mu(X)\leq1$. The intervals $[0,1]$ and $[0,\infty]$ carry their usual orders and Scott topologies. Extended nonnegative arithmetic uses $0\cdot\infty=0$. For a nonnegative lower semicontinuous function $g:X\to[0,\infty]$, the Choquet integral is
\[
 \int_X g\,d\mu
 =\int_0^\infty \mu\bigl(\{x\in X:g(x)>t\}\bigr)\,dt.
\]
Integration against a continuous valuation preserves directed suprema of nonnegative lower semicontinuous functions; see \cite{GoubaultJiaTheron}. On a dcpo, valuations are taken on its Scott topology. The continuous evaluations in \cite{JonesPlotkin} are continuous subprobability valuations in this terminology.

We use the topological Fubini--Tonelli theorem for continuous valuations \cite{GoubaultJiaTheron}. For arbitrary spaces $X,Y$ and continuous valuations $\mu,\nu$, it gives a unique continuous product valuation on the ordinary topological product with values $\mu(U)\nu(V)$ on open rectangles, and identifies its integral with both iterated integrals of any nonnegative lower semicontinuous function. The theorem allows infinite total mass and infinite integral values. The subprobability formulation is also discussed in \cite{JonesThesis,JiaCentral}. Our Scott-product results make this topological theorem applicable to Scott-continuous integrands on the order products considered here.

\begin{theorem}[Fubini--Tonelli]\label{cor:DCPOC-retract-fubini}
Let $P,Q\in\RetrC$, let $\mu$ and $\nu$ be continuous valuations on $\Sig P$ and $\Sig Q$, and let $h:P\times Q\to[0,\infty]$ be Scott continuous. There is a unique continuous valuation $\mu\otimes\nu$ on $\Sig(P\times Q)$ satisfying
\[
 (\mu\otimes\nu)(U\times V)=\mu(U)\nu(V)
 \qquad(U\in\Sc(P),\ V\in\Sc(Q)).
\]
Moreover,
\begin{equation}\label{eq:fubini}
 \begin{aligned}
 \int_{P\times Q}h\,d(\mu\otimes\nu)
 &=\int_P\!\left(\int_Q h(p,q)\,d\nu(q)\right)d\mu(p)\\
 &=\int_Q\!\left(\int_P h(p,q)\,d\mu(p)\right)d\nu(q).
 \end{aligned}
\end{equation}
No finiteness assumption is made on the total masses or the integral values. More generally, for any finite family of objects of $\RetrC$, iterated integration of a nonnegative Scott-continuous function against continuous valuations is independent of the order of integration.
\end{theorem}
\begin{proof}
Proposition~\ref{prop:DCPOC-retract-products} gives
\[
 \Sc(P\times Q)=\Sc(P)\times\Sc(Q).
\]
Hence $h$ is lower semicontinuous for the ordinary product of the factor Scott topologies. The topological Fubini--Tonelli theorem cited above gives the product valuation, its uniqueness, and \eqref{eq:fubini}.

The partial integrals are Scott continuous. For example, if $D\subseteq P$ is directed, Scott continuity of $h$ in its first variable and preservation of directed suprema by integration give
\[
 \int_Q h\bigl(\bigvee D,q\bigr)\,d\nu(q)
 =\bigvee_{p\in D}\int_Q h(p,q)\,d\nu(q).
\]
For a finite family, Proposition~\ref{prop:DCPOC-retract-products} gives the same equality of topologies. Successive adjacent interchanges of integrations use the two-variable result. The same directed-supremum argument makes every partial integral Scott continuous, so all intermediate integrations are defined.
\end{proof}

Together with Proposition~\ref{prop:DCPOC-retract-products}, this proves Theorem~\ref{main:fubini}.

\begin{corollary}\label{cor:fubini}
The conclusions of Theorem~\ref{cor:DCPOC-retract-fubini} hold for any finite family of objects of $\DCPOC$, and in particular for any finite family of its pointed objects in $\DCPOCBot$.
\end{corollary}
\begin{proof}
Every object of $\DCPOC$ is a retract of itself.
\end{proof}

\subsection{The Jones--Plotkin pairing maps and the scope of the result}
For continuous subprobability valuations $\mu,\nu$, the two pairing maps considered in \cite[p.~190]{JonesPlotkin} assign to a Scott-open $W\subseteq P\times Q$ the two iterated integrals of its characteristic function $\chi_W$. Theorem~\ref{cor:DCPOC-retract-fubini} therefore makes these pairing maps equal whenever $P,Q\in\RetrC$. Their common value on $W$ is $(\mu\otimes\nu)(W)$. This establishes the claimed partial affirmative answer to the Jones--Plotkin problem.

The conclusion applies to all continuous valuations on the specified objects; it does not require the valuations to factor through the chosen product representations. It includes, for example, dcpos with countably many nonprincipal ideals by Corollary~\ref{cor:countable-ideals}. The pointed subcategory $\DCPOCBot$ is closed under arbitrary products by Proposition~\ref{prop:DCPOC-products}, while $\RetrC$ supplies closure under retracts and finite products. Centrality of an individual subprobability valuation requires the Fubini identity against valuations on every dcpo \cite[Definition~1]{JiaCentral}; the result here concerns pairs of objects within the stated class. The distinction from a restriction of the valuation monad is discussed in Remark~\ref{rem:DCPOC-valuations}.

\begin{remark}[The scope of the pointed case]\label{rem:pointed-fubini-scope}
The Fubini--Tonelli identity for arbitrary continuous subprobability valuations on all pointed dcpos is equivalent to the corresponding identity on all dcpos. To see the nontrivial implication, let $P,Q$ be arbitrary dcpos, and adjoin new least elements to obtain $P_\bot,Q_\bot$. Write $i:P\to P_\bot$ and $j:Q\to Q_\bot$ for the natural Scott-continuous embeddings. Given valuations $\mu,\nu$, their pushforwards are the continuous subprobability valuations defined by $i_*\mu(U)=\mu(i^{-1}(U))$ and $j_*\nu(V)=\nu(j^{-1}(V))$.

For a Scott-continuous map $h:P\times Q\to[0,\infty]$, define
\[
 \widetilde h(x,y)=
 \begin{cases}
  h(x,y),&x\in P,\ y\in Q,\\
  0,&x=\bot_P\text{ or }y=\bot_Q.
 \end{cases}
\]
This map is Scott continuous. It is monotone; if a directed subset of $P_\bot\times Q_\bot$ has supremum in $P\times Q$, it has a cofinal directed subset contained in $P\times Q$, on which continuity follows from that of $h$. If the supremum has a new least coordinate, all members have that coordinate, so every value of $\widetilde h$ is zero. The pushforward formula
\[
 \int_{P_\bot}f\,d(i_*\mu)=\int_P f\circ i\,d\mu
\]
follows directly from the definition of the integral by open level sets. Applying it to each variable shows that the two iterated integrals of $\widetilde h$ against $i_*\mu$ and $j_*\nu$ are exactly the two iterated integrals of $h$ against $\mu$ and $\nu$. Thus a Fubini theorem for all of $\DCPOBot$ would settle the general question. Corollary~\ref{cor:fubini} establishes the identity on $\DCPOCBot$ and, more generally, on $\DCPOC$.
\end{remark}

\section{Infinite products and sharpness}\label{sec:infinite-products}
The preceding Fubini application rests on a sufficient product criterion. We now examine the limits of that criterion, beginning with a necessary condition that does not assume countability or directed completeness.

\subsection{A necessary condition without completeness assumptions}
We begin with a simple observation about Scott-closed sets.

\begin{lemma}\label{lem:disjoint-ideals}
Let $\{a_j : j\in J\}$ be a set of points in a poset $P$ such that the principal ideals $\dn a_j$ are pairwise disjoint. Then $\bigcup_{j\in J}\dn a_j$ is Scott closed.
\end{lemma}
\begin{proof}
The union is lower. Let $D$ be a directed subset of the union. It lies in one principal ideal. Indeed, if $d\in\dn a_j$, $e\in\dn a_k$ and $f\in D$ is above both, choose $\ell$ with $f\in\dn a_\ell$. Then $d\in\dn a_j\cap\dn a_\ell$ and $e\in\dn a_k\cap\dn a_\ell$, which forces $j=\ell=k$. If $\bigvee D$ exists, it remains below the upper bound $a_j$. Thus the union is closed under existing directed suprema.
\end{proof}

\begin{theorem}\label{thm:necessary-filtered}
Let $(P_i)_{i\in I}$ be a family of nonempty posets. If
\[
 \Sc\!\left(\prod_{i\in I}P_i\right)=\prod_{i\in I}\Sc(P_i),
\]
then all but finitely many factors are filtered.
\end{theorem}
\begin{proof}
Suppose infinitely many factors are not filtered. Choose distinct indices $i_n$, $n\in\N$, and points $a_n,b_n\in P_{i_n}$ having no common lower bound. Choose $x\in P=\prod_iP_i$ with $x_{i_n}=a_n$, and fix arbitrary coordinates elsewhere. Let $y^n$ agree with $x$ except at coordinate $i_n$, where $y^n_{i_n}=b_n$.

For $n\neq m$, the principal ideals $\dn y^n$ and $\dn y^m$ are disjoint: a point in their intersection would have at coordinate $i_n$ a common lower bound of $b_n$ and $a_n$. Hence
\begin{equation}\label{eq:obstruction-closed}
 C=\bigcup_{n\in\N}\dn y^n
\end{equation}
is Scott closed by Lemma~\ref{lem:disjoint-ideals}. Moreover, $x\notin C$, since $a_n\nleq b_n$ for every $n$.

In the ordinary product topology, $y^n$ converges to $x$. For any fixed finite set of coordinates, $y^n$ agrees with $x$ on those coordinates for all sufficiently large $n$. Thus $x$ belongs to the product closure of $C$, although $x\notin C$. The Scott-closed set $C$ is not product-closed, contradicting the assumed equality.
\end{proof}

Theorem~\ref{thm:necessary-filtered} concerns arbitrary posets. It is consistent with the least-element criterion for $L$-dcpos in \cite[Theorem~7.3]{XuDomains}. An $L$-\emph{dcpo} is a dcpo whose principal ideals are complete lattices. In such a poset, let $\bot_x$ be the least element of $\dn x$. If $z\leq x$, then $\bot_z=\bot_x$. Indeed, $\bot_z\leq z\leq x$ gives $\bot_x\leq \bot_z$, since $\bot_x$ is least in $\dn x$. Also $\bot_x\leq z$, so the least-element property of $\bot_z$ gives $\bot_z\leq \bot_x$. Consequently, in a filtered $L$-dcpo, all the $\bot_x$ coincide and form a global least element. Thus filteredness and existence of a least element are equivalent within that class. For general posets they are different, as Subsection~\ref{subsec:alex-countable} shows.

\begin{example}\label{ex:antichains}
Let every $P_n$ be the two-point antichain. Each factor is a finite dcpo and has an empty complete test family. Its countable order product is an antichain, so its Scott topology is discrete, whereas the ordinary product of the factor discrete topologies is not discrete. This is the obstruction recorded in \cite[Section~5]{XuJi}; it is also an immediate special case of Theorem~\ref{thm:necessary-filtered}.
\end{example}

\subsection{Countable products with Alexandrov Scott topologies}\label{subsec:alex-countable}
For countable families of posets whose Scott topologies are Alexandrov, the necessary condition in Theorem~\ref{thm:necessary-filtered} is also sufficient.

\begin{samepage}
\begin{theorem}\label{thm:alex-countable}
Let $(P_i)_{i\in I}$ be an at most countable family of nonempty posets such that $\Sc(P_i)=\Alex(P_i)$ for every $i$. Then
\begin{equation}\label{eq:alex-criterion}
 \Sc\!\left(\prod_{i\in I}P_i\right)=\prod_{i\in I}\Sc(P_i)
\end{equation}
if and only if all but finitely many $P_i$ are filtered.
\end{theorem}
\end{samepage}
\begin{proof}
Necessity follows from Theorem~\ref{thm:necessary-filtered}. If $I$ is finite, the topology equality follows from Lemma~\ref{lem:empty-tests} and Theorem~\ref{thm:finite-product}, and the finiteness condition is automatic.

Suppose that $I$ is countably infinite and that the exceptional set $E$ of factors that are not filtered is finite. Enumerate the remaining indices as $i_0,i_1,\ldots$. Let
\[
 F_n=E\cup\{i_0,\ldots,i_n\}.
\]
Fix $x\in W\in\Sc(P)$, where $P=\prod_iP_i$. Since each $\up x_i$ is Scott open, the sets
\begin{equation}\label{eq:principal-cylinders}
 B_n=\{y\in P:y_i\geq x_i\text{ for all }i\in F_n\}
\end{equation}
are a neighbourhood base at $x$ in the ordinary product topology.

Suppose that no $B_n$ is contained in $W$. Choose $y^n\in B_n\setminus W$ for every $n$. For each $k\in\N$, filteredness of $P_{i_k}$ gives a common lower bound $b_{i_k}$ of the finite set
\[
 \{x_{i_k},y^0_{i_k},\ldots,y^{k-1}_{i_k}\}.
\]
For $k=0$, take $b_{i_0}=x_{i_0}$. Define $z^n\in P$ by
\begin{equation}\label{eq:diagonal-truncation}
 z_i^n=
 \begin{cases}
 x_i,&i\in F_n,\\
 b_i,&i\notin F_n.
 \end{cases}
\end{equation}
For $i\in F_n$, one has $z_i^n=x_i\leq y_i^n$. If $i=i_k\notin F_n$, then $k>n$, so $b_i\leq y_i^n$ by construction. Thus $z^n\leq y^n$. Upperness of $W$ and $y^n\notin W$ imply $z^n\notin W$.

On the other hand, $z^n\leq z^{n+1}$ and every coordinate eventually equals the corresponding coordinate of $x$. Therefore $\bigvee_nz^n=x$. Scott openness of $W$ now gives $z^n\in W$ for some $n$, a contradiction. Hence some $B_n$ is contained in $W$, and $W$ is product-open. Equation~\eqref{eq:always-inclusion} completes the proof.
\end{proof}

\begin{corollary}\label{cor:omega-countable}
For every at most countable index set $I$,
\[
 \Sc\bigl((\omstar)^I\bigr)=\prod_{i\in I}\Sc(\omstar).
\]
In particular, infinitely many factors may lack least elements even when the Scott-product equality holds.
\end{corollary}
\begin{proof}
The chain $\omstar$ is Noetherian, so its Scott topology is Alexandrov by Lemma~\ref{lem:empty-tests}. It is filtered and has no least element. Apply Theorem~\ref{thm:alex-countable}.
\end{proof}

Theorem~\ref{thm:alex-countable} does not require directed completeness. For dcpos, its factor hypothesis is equivalent to Noetherianity by Lemma~\ref{lem:empty-tests}. For general posets it is weaker: the usual order on $\mathbb Z$ is filtered and satisfies $\Sc(\mathbb Z)=\Alex(\mathbb Z)$, but is neither a dcpo nor Noetherian. The points $b_i$ in \eqref{eq:diagonal-truncation} depend on the chosen sequence $(y^n)$; no global least elements are used.

\subsection{Powers of the reverse natural-number chain}\label{subsec:omega-powers}
We now show that the countability hypothesis in Corollary~\ref{cor:omega-countable} is exact.

\begin{theorem}\label{thm:omega-powers}
For every index set $I$,
\[
 \Sc\bigl((\omstar)^I\bigr)=\prod_{i\in I}\Sc(\omstar)
 ~\Longleftrightarrow~ |I|\leq\aleph_0.
\]
\end{theorem}
\begin{proof}
The countable case is Corollary~\ref{cor:omega-countable}. Suppose that $I$ is uncountable, and write $P=(\omstar)^I$. Its elements are functions $f:I\to\N$, and its order is
\[
 f\leq_P g~\Longleftrightarrow~ f(i)\geq g(i)\text{ numerically for every }i\in I.
\]
The zero function $\mathbf0$ is the greatest element. The poset $P$ is a dcpo; directed suprema are coordinatewise numerical minima.

For each integer $n\geq1$, put
\begin{equation}\label{eq:closed-levels}
 C_n=\left\{f\in P:
          \bigl|\{i\in I:f(i)<n\}\bigr|\leq n-1\right\},
 ~ C=\bigcup_{n\geq1}C_n,
\end{equation}
where the inequalities $f(i)<n$ are numerical. Each $C_n$ is closed in the ordinary product topology. Indeed, its complement is the union, over all $n$-element subsets $F\subseteq I$, of the open cylinders
\[
 \{f\in P:f(i)<n\text{ for every }i\in F\}.
\]
The coordinate set $\{0,\ldots,n-1\}$ is upper in $\omstar$ and hence Scott open. By \eqref{eq:always-inclusion}, each $C_n$ is also Scott closed.

We claim that $C$ is Scott closed. It is lower as a union of lower sets. Let $D\subseteq C$ be directed, and choose $f_0\in D$. Since $I$ is uncountable and
\[
 I=\bigcup_{k\in\N}\{i\in I:f_0(i)\leq k\},
\]
there is an integer $k\geq1$ for which the set $H=\{i:f_0(i)\leq k\}$ is infinite. The set
\[
 D_0=\{d\in D:f_0\leq_P d\}
\]
is a cofinal directed subset of $D$. For every $d\in D_0$, one has $d(i)\leq f_0(i)\leq k$ numerically on $H$. Therefore $d$ cannot belong to any $C_n$ with $n>k$, since it would have infinitely many coordinates with value less than $n$. As $d\in C$, it follows that
\[
 D_0\subseteq C_1\cup\cdots\cup C_k.
\]
The set on the right is a finite union of Scott-closed sets and hence Scott closed. Thus
\[
 \bigvee D=\bigvee D_0\in C_1\cup\cdots\cup C_k\subseteq C.
\]
This proves the claim.

The point $\mathbf0$ does not belong to $C$. Nevertheless, it belongs to the closure of $C$ in the ordinary product topology. To see this, let a basic neighbourhood of $\mathbf0$ restrict a finite set $F$ of coordinates, and write $m=|F|$. Define
\begin{equation}\label{eq:finite-zero}
 f_F(i)=
 \begin{cases}
 0,&i\in F,\\
 m+1,&i\notin F.
 \end{cases}
\end{equation}
This point lies in the neighbourhood, since it agrees with $\mathbf0$ on all restricted coordinates. Moreover,
\[
 \{i:f_F(i)<m+1\}=F,
\]
so $f_F\in C_{m+1}\subseteq C$. Hence $C$ is Scott closed but not product-closed. The two topologies are different.
\end{proof}

\begin{corollary}\label{cor:sharpness}
There is a countable Noetherian chain without a least element whose Scott topology commutes with every countable power and with no uncountable power.
\end{corollary}
\begin{proof}
Take $\omstar$ and apply Theorem~\ref{thm:omega-powers}.
\end{proof}

The obstruction in Theorem~\ref{thm:omega-powers} differs from that in Theorem~\ref{thm:necessary-filtered}: every factor in the former is filtered. In particular, filteredness of all factors does not suffice for arbitrary products, even when every factor is a countable Noetherian chain. The construction uses no set-theoretic hypothesis beyond the usual axioms of set theory with choice.

We next determine which powers of $\omstar$ belong to $\DCPOC$. The following description of their direct factors will be useful.

\begin{lemma}\label{lem:omega-power-factors}
Let $I$ be a set. If
\[
 (\omstar)^I\cong\prod_{\lambda\in\Lambda}Q_\lambda
\]
is a product representation by nonempty posets, then there is a partition
\[
 I=\coprod_{\lambda\in\Lambda}I_\lambda
\]
such that $Q_\lambda\cong(\omstar)^{I_\lambda}$ for every $\lambda\in\Lambda$. Empty parts correspond to one-point factors.
\end{lemma}
\begin{proof}
Write $P=(\omstar)^I$, with greatest element $\mathbf0$. Every $Q_\lambda$ has a greatest element. For $i\in I$, let $e_i$ take the value $1$ at coordinate $i$ and $0$ elsewhere. These are exactly the coatoms of $P$. A coatom in a product has exactly one coordinate different from the greatest element, and that coordinate is a coatom of its factor. Hence each $e_i$ belongs to a unique factor; let $I_\lambda$ consist of the indices belonging to $Q_\lambda$.

Under the given representation, let $E_\lambda:P\to P$ retain the $Q_\lambda$ coordinate and replace every other coordinate by its greatest element. Let $F_\lambda$ replace the $Q_\lambda$ coordinate by its greatest element and retain all other coordinates. For every $p\in P$,
\[
 E_\lambda(p)\wedge F_\lambda(p)=p,
 ~
 E_\lambda(p)\vee F_\lambda(p)=\mathbf0.
\]
Since the original order on $P$ is the reverse coordinatewise order, it follows that, for each $i\in I$, the two numerical values $E_\lambda(p)(i)$ and $F_\lambda(p)(i)$ are $0$ and $p(i)$.

If $p(i)>0$, then $p\leq e_i$. When $i\in I_\lambda$, monotonicity and $E_\lambda(e_i)=e_i$ give $E_\lambda(p)\leq e_i$. Consequently $E_\lambda(p)(i)\geq1$, so it equals $p(i)$. When $i\notin I_\lambda$, the same argument applied to $F_\lambda$ gives $F_\lambda(p)(i)=p(i)$ and hence $E_\lambda(p)(i)=0$. The conclusion is also immediate when $p(i)=0$. Thus
\[
 E_\lambda(p)(i)=
 \begin{cases}
 p(i),&i\in I_\lambda,\\
 0,&i\notin I_\lambda.
 \end{cases}
\]
The image of $E_\lambda$ is therefore the set of all functions supported on $I_\lambda$, which is order isomorphic both to $Q_\lambda$ and to $(\omstar)^{I_\lambda}$.
\end{proof}

\begin{samepage}
\begin{theorem}\label{thm:omega-power-membership}
For every set $I$, the following are equivalent:
\begin{enumerate}
\item $I$ is finite.
\item $(\omstar)^I$ admits a countable complete test family.
\item $(\omstar)^I$ belongs to $\DCPOC$.
\end{enumerate}
Moreover, the categorical product of a countably infinite family of copies of $\omstar$ does not exist in $\DCPOC$.
\end{theorem}
\end{samepage}
\begin{proof}
A finite product of Noetherian posets is Noetherian. Indeed, for a directed subset, choose a member attaining the greatest value in each coordinate and then take a common upper bound of these finitely many members. Thus (1) implies (2), and (2) implies (3) by Definition~\ref{def:DCPOC}.

Suppose that $I$ is infinite, and choose distinct indices $i_0,i_1,\ldots$. For every $x\in(\omstar)^I$, define $x^k$ by
\[
 x^k(i)=
 \begin{cases}
 x(i)+1,&i=i_n\text{ for some }n\geq k,\\
 x(i),&\text{otherwise}.
 \end{cases}
\]
Then $x^k\leq x^{k+1}$, every $x^k$ differs from $x$, and $\bigvee_kx^k=x$. Hence every element of $(\omstar)^I$ is an unattained directed supremum. This poset is uncountable, so Lemma~\ref{lem:test-suprema} excludes a countable complete test family. This proves (2)$\Rightarrow$(1).

Now suppose that (3) holds, and choose a representation as in Definition~\ref{def:DCPOC}. By Lemma~\ref{lem:omega-power-factors}, its factors have the form $(\omstar)^{I_\lambda}$ for a partition $(I_\lambda)_{\lambda\in\Lambda}$ of $I$. Since every factor admits a countable complete test family, the equivalence already proved shows that every $I_\lambda$ is finite. Moreover, $(\omstar)^{I_\lambda}$ has no least element whenever $I_\lambda$ is nonempty. Only finitely many such factors are allowed, so only finitely many $I_\lambda$ are nonempty. Therefore $I$ is finite.

To prove the final assertion, note that the one-point dcpo $\mathbf1$ and the two-element chain $2$ belong to $\DCPOC$. If a family in this full subcategory has a categorical product, maps from $\mathbf1$ show that the product projections give a bijection onto the usual Cartesian product of the underlying sets. This bijection preserves order because the projections are monotone. It also reflects order: a coordinatewise comparable pair defines compatible maps from $2$ to the factors, and the product property gives a map from $2$ to the categorical product with the prescribed endpoints. Thus any categorical product in $\DCPOC$ is order isomorphic to the usual order product. A categorical product of a countably infinite family of copies of $\omstar$ would consequently be isomorphic to $(\omstar)^\N$, contrary to the equivalence above.
\end{proof}

\section{Structural properties of \texorpdfstring{$\DCPOC$}{DCPO-C}}\label{sec:DCPOC-properties}
We now study the full subcategory introduced in Definition~\ref{def:DCPOC}. All objects and all factors remain nonempty, and all morphisms are Scott continuous. We write $\mathbf1$ for a one-point dcpo and $2=\{0<1\}$ for the two-point chain. In addition to closure properties inherited from $\mathbf{DCPO}$, we consider whether the corresponding categorical constructions can exist internally in $\DCPOC$.

\subsection{Products, copowers and principal ideals}

Proposition~\ref{prop:DCPOC-products} gives products of families of objects of $\DCPOC$ whenever all but finitely many members are pointed. In particular, $\DCPOCBot$ has arbitrary products, with Scott topologies equal to the corresponding product topologies. Its objects are precisely arbitrary products of pointed dcpos admitting countable complete test families; all Scott-continuous maps between them remain morphisms. A coproduct of copies of a fixed object indexed by a set $A$ is called an $A$-fold \emph{copower}.

\begin{proposition}\label{prop:DCPOC-generation}
The following statements hold.
\begin{enumerate}
\item $\DCPOC$ is the smallest full subcategory of $\mathbf{DCPO}$ that is closed under order isomorphisms, contains every dcpo with a countable complete test family, and is closed under finite products and arbitrary products of its pointed objects, formed in $\mathbf{DCPO}$.
\item For every nonempty set $A$ and every $P\in\DCPOC$, the coproduct of $A$ copies of $P$ exists in $\DCPOC$ and is the order product $A\times P$, where $A$ is regarded as an antichain.
\item Every principal ideal of an object of $\DCPOC$ belongs to $\DCPOC$.
\item The coproduct of a nonempty at most countable family of dcpos with countable complete test families again admits a countable complete test family.
\end{enumerate}
\end{proposition}
\begin{proof}
The closure properties in (1) follow from Proposition~\ref{prop:DCPOC-products}. Conversely, let $\mathcal A$ be a full subcategory closed under order isomorphisms with the stated properties, and write $P=\prod_{i\in I}P_i$ as in Definition~\ref{def:DCPOC}. Let $E\subseteq I$ be the finite set of factors without least elements. Each $P_i$ belongs to $\mathcal A$, and
\[
 P\cong
 \left(\prod_{i\in E}P_i\right)
 \times
 \left(\prod_{i\in I\setminus E}P_i\right).
\]
The first factor is a finite product, and the second is a product of pointed objects. Hence $P$ belongs to $\mathcal A$.

For (2), the antichain $A$ is Noetherian and therefore belongs to $\DCPOC$. Proposition~\ref{prop:DCPOC-products} gives $A\times P\in\DCPOC$. This order product is the disjoint union of the copies $\{a\}\times P$, so it is their coproduct in $\mathbf{DCPO}$ and hence in the full subcategory.

For (3), choose a representation $P\cong\prod_{i\in I}P_i$. A principal ideal has the representation
\[
 \dn(x_i)_{i\in I}\cong\prod_{i\in I}\dn x_i.
\]
Each $\dn x_i$ admits a countable complete test family by Lemma~\ref{lem:test-closed}. Whenever $P_i$ has a least element, that element also belongs to and is least in $\dn x_i$. Thus the displayed product satisfies Definition~\ref{def:DCPOC}.

Finally, a directed subset of a disjoint union lies in a single summand. The union of countable complete test families for at most countably many summands is consequently a countable complete test family for their disjoint union, proving (4).
\end{proof}

For dcpos $P$ and $Q$, write $[P\to Q]$ for the set of Scott-continuous maps ordered pointwise. The full subcategory $\DCPOC$ inherits the standard enrichment of $\mathbf{DCPO}$; see \cite[Section~3.2.2]{AbramskyJung}.

\begin{proposition}\label{prop:DCPOC-enrichment}
The full subcategory $\DCPOC$ is enriched over $\mathbf{DCPO}$: each hom-set, ordered pointwise, is a dcpo, and composition is Scott continuous. The Scott-space functor
\[
 \Sig:\DCPOC\longrightarrow\mathbf{Top}_0
\]
is fully faithful and preserves products of families in which all but finitely many objects are pointed. In particular, it preserves finite products.
\end{proposition}
\begin{proof}
If $(f_i)_{i\in I}$ is a directed family of Scott-continuous maps $P\to Q$, its pointwise supremum $f(x)=\bigvee_i f_i(x)$ is Scott continuous. Indeed, for directed $D\subseteq P$,
\[
 f\left(\bigvee D\right)
 =\bigvee_i\bigvee_{d\in D}f_i(d)
 =\bigvee_{d\in D}\bigvee_i f_i(d)
 =\bigvee_{d\in D}f(d),
\]
where the common family of values is directed. For a directed family of composable pairs $(g_i,f_i)$, directedness similarly gives
\[
 \left(\bigvee_i g_i\right)\circ\left(\bigvee_i f_i\right)
 =\bigvee_i(g_i\circ f_i).
\]
Thus composition is Scott continuous.

A map between Scott spaces of dcpos is topologically continuous exactly when it is Scott continuous as an order map. Hence $\Sig$ is fully faithful. The assertion about products is Proposition~\ref{prop:DCPOC-products}.
\end{proof}

\subsection{Retracts, idempotents and adjoints}
The interval retraction in Proposition~\ref{prop:DCPOC-retract-counterexample} yields several obstructions to categorical closure.

Recall that an idempotent $u:B\to B$ \emph{splits} if there are an object $E$ and arrows $j:E\to B$ and $s:B\to E$ such that $js=u$ and $sj=\operatorname{id}_E$. A category is \emph{idempotent complete} if every idempotent splits.

\begin{proposition}\label{prop:DCPOC-idempotents}
The category $\DCPOC$ is not closed under Scott-continuous retracts and is not idempotent complete. With $B,e,r$ as in \eqref{eq:interval-retraction}, put $u=er$. The parallel arrows $\operatorname{id}_B,u:B\to B$ have neither an equalizer nor a coequalizer in $\DCPOC$. Consequently, $\DCPOC$ is not finitely complete and does not have all pullbacks.
\end{proposition}
\begin{proof}
The failure of closure under retracts follows from Proposition~\ref{prop:DCPOC-retract-counterexample}. The map $u$ is an idempotent endomorphism in $\DCPOC$, since the subcategory is full. If $u$ split through an object $E\in\DCPOC$, with maps $j:E\to B$ and $s:B\to E$, then
\[
 rj:E\longrightarrow I
 ~\hbox{and}~
 se:I\longrightarrow E
\]
would be mutually inverse Scott-continuous maps. This would imply $I\in\DCPOC$, a contradiction.

Suppose that $j:E\to B$ were an equalizer of $\operatorname{id}_B$ and $u$ in $\DCPOC$. Since $u^2=u$, the equalizer property gives $s:B\to E$ with $js=u$. Now $jsj=uj=j$, so the monicity of $j$ yields $sj=\operatorname{id}_E$. This would split $u$ in $\DCPOC$.

Dually, if $q:B\to E$ were a coequalizer, then $qu=q$, and the coequalizer property would give $j:E\to B$ with $jq=u$. The equality $qjq=qu=q$ and the epimorphicity of $q$ would give $qj=\operatorname{id}_E$, again splitting $u$.

Thus the stated equalizer and coequalizer do not exist. Finite completeness fails. Since finite products exist by Proposition~\ref{prop:DCPOC-products}, the existence of all pullbacks would imply the existence of all equalizers: an equalizer of $f,g$ is the pullback of $(f,g)$ along the diagonal. Hence not all pullbacks exist.
\end{proof}

\begin{proposition}\label{prop:DCPOC-no-adjoints}
The inclusion $\DCPOC\hookrightarrow\mathbf{DCPO}$ has neither a left adjoint nor a right adjoint.
\end{proposition}
\begin{proof}
An isomorphism-closed full reflective subcategory is closed under products that exist in the ambient category. Indeed, for such a product $P=\prod_iP_i$, let $\eta:P\to R$ be a reflection arrow. Each projection factors through $\eta$, and the product property gives $r:R\to P$ with $r\eta=\operatorname{id}_P$. Since $(\eta r)\eta=\eta=\operatorname{id}_R\eta$, uniqueness in the reflection property gives $\eta r=\operatorname{id}_R$. Thus $P\cong R$ belongs to the subcategory. However, $\omstar\in\DCPOC$ and $(\omstar)^\N\notin\DCPOC$ by Theorem~\ref{thm:omega-power-membership}. Hence the inclusion has no left adjoint.

For the right-adjoint assertion, let $I=[0,1]$, and retain the retraction $e:I\to B$, $r:B\to I$ from \eqref{eq:interval-retraction}. Suppose that $\varepsilon:S\to I$, with $S\in\DCPOC$, were a coreflection arrow. There would be $w:B\to S$ with $\varepsilon w=r$. Set $s=we:I\to S$. Then $\varepsilon s=\operatorname{id}_I$, and
\[
 \varepsilon(s\varepsilon)=\varepsilon
 =\varepsilon\operatorname{id}_S.
\]
The uniqueness in the coreflection property, applied to the source $S$, gives $s\varepsilon=\operatorname{id}_S$. This would make $I$ isomorphic to an object of $\DCPOC$, contrary to Proposition~\ref{prop:DCPOC-retract-counterexample}.
\end{proof}

\begin{proposition}\label{prop:pointed-not-reflective}
The full subcategory $\DCPOBot$ is not reflective in $\mathbf{DCPO}$. The full subcategory $\DCPOCBot$ is reflective in neither $\mathbf{DCPO}$ nor $\DCPOC$.
\end{proposition}
\begin{proof}
Let $A=\{a,b\}$ be the two-point antichain. Suppose that $\eta:A\to R$ were a reflection arrow into any of the indicated pointed subcategories. The two Scott-continuous maps $A\to2$ with values $(0,1)$ and $(1,0)$ must factor through $\eta$. Therefore $\eta(a)$ and $\eta(b)$ are incomparable, and neither is the least element $\bot_R$ of $R$.

The constant map $u:R\to2$ with value $1$ and the characteristic map $v$ of $R\setminus\{\bot_R\}$ are Scott continuous. Indeed, $R\setminus\{\bot_R\}$ is Scott open: a directed supremum different from $\bot_R$ has a member different from $\bot_R$. But $u\eta=v\eta$ and $u\ne v$, contradicting uniqueness in the reflection property. The objects $A$ and $2$ both belong to $\DCPOC$, so the argument also applies to the inclusion $\DCPOCBot\hookrightarrow\DCPOC$.
\end{proof}

This differs from the standard lifting adjunction. Let $\mathbf{DCPO}_{\bot!}$ have all pointed dcpos as objects and only strict Scott-continuous maps, meaning maps that preserve the least element. Adjoining a new least element gives a left adjoint $L(P)=P_\bot$ to the forgetful functor $U:\mathbf{DCPO}_{\bot!}\to\mathbf{DCPO}$; see \cite[Section~3.2.5]{AbramskyJung}. Every Scott-continuous $f:P\to UQ$ has the unique strict extension $\bar f:P_\bot\to Q$ with $\bar f(\bot)=\bot_Q$. The functor $U$ is not full: the constant map $2\to2$ with value $1$ is Scott continuous but is not strict. This adjunction therefore does not make the full subcategory $\DCPOBot$ reflective.

\subsection{Coproducts and subdcpos}

The next observation ensures that failure of membership of a disjoint union also excludes a coproduct internal to the full subcategory.

\begin{lemma}\label{lem:internal-coproducts}
Let $\mathcal A$ be a full subcategory of nonempty dcpos containing the two-element chain $2$. If a nonempty family $(P_i)_{i\in I}$ of objects of $\mathcal A$ has a coproduct in $\mathcal A$, then that coproduct, with its injections, is order isomorphic to the usual disjoint union of the $P_i$.
\end{lemma}
\begin{proof}
Let $C$ be such a coproduct, with injections $\iota_i:P_i\to C$. For each $i\in I$, its universal property gives a Scott-continuous map $h_i:C\to2$ that is constantly $1$ on $\iota_i(P_i)$ and constantly $0$ on every other summand. Pointwise finite meets and arbitrary joins of Scott-continuous maps to $2$ are Scott continuous, since their inverse images of $\{1\}$ are finite intersections and arbitrary unions of Scott-open sets. Uniqueness in the coproduct property therefore gives
\[
 h_i\wedge h_j=0~(i\ne j),
 ~
 \bigvee_{i\in I}h_i=1.
\]
Thus $U_i=h_i^{-1}(1)$ form a disjoint Scott-open partition of $C$.

Choose $a_i\in P_i$. There is a Scott-continuous map $r_i:C\to P_i$ whose restriction to the $i$th summand is the identity and whose restriction to every other summand is constantly $a_i$. In particular, $r_i\iota_i=\operatorname{id}_{P_i}$. Define
\[
 s(x)=\iota_i(r_i(x))~(x\in U_i).
\]
Comparable points belong to the same $U_i$, and every directed subset lies in one $U_i$, together with its supremum. Consequently $s$ is monotone and preserves directed suprema. Since $s\iota_i=\iota_i$ for every $i$, uniqueness gives $s=\operatorname{id}_C$. Hence $U_i=\iota_i(P_i)$. The maps $\iota_i$ are order embeddings because they have the left inverses $r_i$, and there are no comparisons between different $U_i$. This proves the assertion.
\end{proof}

\begin{lemma}\label{lem:DCPOC-powerset-obstructions}
Let
\[
 B=\mathcal P(\N),~
 B^+=\mathcal P(\N)\setminus\{\varnothing\},~
 Z=\mathbf1\amalg B,
\]
where the powersets are ordered by inclusion and $\amalg$ denotes disjoint union. Then $B\in\DCPOC$, whereas $B^+$ and $Z$ do not belong to $\DCPOC$.
\end{lemma}
\begin{proof}
Since $B\cong2^\N$, it belongs to $\DCPOC$. Every infinite subset of $\N$ is the unattained supremum of its directed family of nonempty finite subsets, in each of $B$, $B^+$ and the $B$ summand of $Z$. There are uncountably many such subsets. Lemma~\ref{lem:test-suprema} therefore shows that none of $B$, $B^+$ and $Z$ admits a countable complete test family.

We show that every product representation of $Z$ has at most one nonsingleton factor. Here a comparability component means an equivalence class under finite zigzags of comparable points. The poset $Z$ has exactly two such components: its isolated point and the connected poset $B$. In a product representation of $Z$, every coordinate of the isolated point must itself be isolated in its factor. If two factors were nonsingleton, changing either or both of their isolated coordinates would give four points in different comparability components. Indeed, coordinate projections send comparable zigzags to comparable zigzags, and an isolated coordinate cannot be joined to a different coordinate value. This contradicts the existence of only two components.

Now consider a product representation $B^+\cong\prod_{\lambda\in\Lambda}Q_\lambda$. The minimal elements of $B^+$ are its singletons, and every element is the join of the minimal elements below it. A point in a product is minimal exactly when each of its coordinates is minimal. Given $q\in Q_\lambda$, extend it to a point of the product and take a minimal point below that point. Its $\lambda$ coordinate is a minimal element below $q$. Thus every element of every factor lies above a minimal element.

If a factor $Q_\lambda$ had a unique minimal element $m$, every minimal point of the product would have $\lambda$ coordinate $m$. For any point $x$ of the product, replacing its $\lambda$ coordinate by $m$ would still give an upper bound for all the minimal points below $x$. Since $x$ is their join, this replacement must equal $x$. Hence $Q_\lambda$ would be a singleton. Every nonsingleton factor therefore has at least two minimal elements.

Binary joins exist in the factors and are computed coordinatewise in the product. If two factors were nonsingleton, choose two distinct minimal elements in each, and fix minimal elements in all other factors using a fixed minimal point of the product. The resulting four combinations are distinct minimal points. The join of the two diagonal combinations is above all four. This is impossible in $B^+$, where the join of two distinct minimal elements is a two-element subset and has exactly two minimal elements below it. Thus every product representation of $B^+$ also has at most one nonsingleton factor.

If either $Z$ or $B^+$ belonged to $\DCPOC$, its representing product would consequently have exactly one nonsingleton factor. The poset itself would then admit a countable complete test family, contrary to the first paragraph.
\end{proof}

\begin{proposition}\label{prop:DCPOC-colimit-obstructions}
The category $\DCPOC$ has no initial object and does not have all binary coproducts or all pushouts. Moreover, it is closed under neither nonempty Scott-open subdcpos nor nonempty Scott-closed subdcpos.
\end{proposition}
\begin{proof}
Every object is nonempty and hence has two distinct constant maps to $2\in\DCPOC$. Therefore there is no initial object.

Let $B=\mathcal P(\N)$. If $\mathbf1$ and $B$ had a coproduct in $\DCPOC$, Lemma~\ref{lem:internal-coproducts} would identify it with $\mathbf1\amalg B$, contrary to Lemma~\ref{lem:DCPOC-powerset-obstructions}.

Let $A_2=\{a_0,a_1\}$ be the two-point antichain, and consider the span
\[
 A_2\xleftarrow{i}\mathbf1\xrightarrow{j}B,
 ~ i(*)=a_0,~ j(*)=\varnothing.
\]
All three objects belong to $\DCPOC$. A compatible cocone with target $R$ consists of an arbitrary Scott-continuous map $B\to R$ and an arbitrary choice of the image of $a_1$; the image of $a_0$ is forced by compatibility. Thus a pushout in $\DCPOC$ would be a coproduct of $B$ and $\mathbf1$, which has just been excluded.

The set $B^+=B\setminus\{\varnothing\}$ is Scott open in $B$ and is a dcpo, but it does not belong to $\DCPOC$ by Lemma~\ref{lem:DCPOC-powerset-obstructions}. For the Scott-closed case, Proposition~\ref{prop:DCPOC-products} gives $A_2\times B\in\DCPOC$. Its nonempty subset
\[
 F=(\{a_0\}\times\{\varnothing\})
   \cup(\{a_1\}\times B)
\]
is lower and closed under directed suprema, since every directed subset lies in one of the two components. Hence $F$ is a Scott-closed subdcpo. But $F\cong\mathbf1\amalg B\notin\DCPOC$, proving the remaining assertion.
\end{proof}

\subsection{Function spaces and valuations}

The enrichment above does not imply that the dcpo $[P\to Q]$ is an object of $\DCPOC$. Although $\mathbf{DCPO}$ is cartesian closed \cite[Section~3.2.2]{AbramskyJung}, the following small example rules out cartesian closure of $\DCPOC$.

\begin{proposition}\label{prop:DCPOC-not-ccc}
The category $\DCPOC$ is not cartesian closed. More precisely, there are countable Noetherian complete lattices $H$ and $2$ in $\DCPOC$ such that the function dcpo $[H\to2]$ does not belong to $\DCPOC$, and no exponential $2^H$ exists in $\DCPOC$.
\end{proposition}
\begin{proof}
Let
\[
 H=\{\bot\}\oplus\N_{\mathrm{antichain}}\oplus\{\top\},
 ~ 2=\{0<1\},
\]
where the displayed ordinal sum places every natural number strictly between $\bot$ and $\top$. The poset $H$ is a complete lattice: distinct natural numbers have meet $\bot$ and join $\top$. Both $H$ and $2$ are Noetherian, so Lemma~\ref{lem:empty-tests} gives an empty complete test family for each.

Characteristic functions identify $[H\to2]$ with the complete lattice
\[
 L=\Sc(H)
  =\{\varnothing\}
    \cup\bigl\{\{\top\}\cup B:B\subseteq\N\bigr\}
    \cup\{H\},
\]
ordered by inclusion. For every infinite $B\subseteq\N$, the element $u_B=\{\top\}\cup B$ is the supremum of the directed family
\[
 \bigl\{\{\top\}\cup F:F\subseteq B,\ F\text{ finite}\bigr\},
\]
which does not contain $u_B$. Lemma~\ref{lem:test-suprema} therefore forces any complete test family on $L$ to contain a test with supremum $u_B$ for every infinite $B$. Consequently, $L$ has no countable complete test family.

Moreover, $L$ has a least element and a least nonzero element, namely $\varnothing$ and $\{\top\}$. A product of nonempty posets with a least element has a least element in each factor. If two factors are nontrivial, choose in each an element strictly above its least element. The corresponding two nonzero axis points have only the product least element as a common lower bound, so the product cannot have a least nonzero element. Hence every product representation of $L$ has at most one nontrivial factor. Membership of $L$ in $\DCPOC$ would then imply that $L$ itself has a countable complete test family, a contradiction.

Finally, suppose an exponential $E=2^H$ existed in $\DCPOC$, with evaluation $E\times H\to2$. The universal property at the one-point object identifies the elements $e\in E$ with the Scott-continuous maps $f_e:H\to2$. Monotonicity of evaluation gives $f_e\leq f_{e'}$ whenever $e\leq e'$. Conversely, if $f\leq g$, define
\[
 h:2\times H\to2,~ h(0,x)=f(x),~ h(1,x)=g(x).
\]
This map is monotone. Since $2\times H$ is Noetherian, it is Scott continuous. The exponential property gives a Scott-continuous map $k:2\to E$ whose endpoints correspond to $f$ and $g$. Thus $e_f\leq e_g$. The elementwise bijection is therefore an order isomorphism $E\cong[H\to2]=L$, contradicting $L\notin\DCPOC$.
\end{proof}

\begin{remark}\label{rem:DCPOC-valuations}
Write $\mathcal V_{\leq1}(P)$ for the dcpo of continuous subprobability valuations on $\Sig P$, ordered pointwise; see \cite{JonesThesis,JiaCentral}. On the one-point dcpo $\mathbf1$, such a valuation is determined by its total mass, which can be any member of $[0,1]$. Therefore
\[
 \mathcal V_{\leq1}(\mathbf1)\cong[0,1]\notin\DCPOC.
\]
Although $\mathbf1\in\DCPOC$, the continuous subprobability valuation functor does not restrict to an endofunctor of $\DCPOC$. In particular, Corollary~\ref{cor:fubini} does not give a restriction of the continuous subprobability valuation monad to this subcategory.
\end{remark}

\subsection{Sobriety of semilattices}

A nonempty closed subset is \emph{irreducible} if any two nonempty relatively open subsets intersect. A space is \emph{sober} if each irreducible closed subset is the closure of a unique point.

\begin{proposition}\label{prop:join-sober-product}
Let $P$ be a dcpo with binary joins. If
\[
 \Sc(P\times P)=\Sc(P)\times\Sc(P),
\]
then $\Sig P$ is sober.
\end{proposition}
\begin{proof}
The map $\vee:P\times P\to P$ preserves directed suprema. Indeed, if $D\subseteq P\times P$ is directed, then the upper bounds of $\{x\vee y:(x,y)\in D\}$ are exactly the common upper bounds of both coordinate projections of $D$. Hence
\[
 \bigvee_{(x,y)\in D}(x\vee y)
 =\left(\bigvee\pi_1(D)\right)\vee
  \left(\bigvee\pi_2(D)\right).
\]
The assumed topology equality therefore makes $\vee:\Sig P\times\Sig P\to\Sig P$ continuous.

Let $F$ be an irreducible Scott-closed subset of $P$. Its diagonal $\Delta F$ is dense in $F\times F$, since every nonempty basic open subset of $F\times F$ meets $\Delta F$ by irreducibility. The closed set $\vee^{-1}(F)$ contains $\Delta F$, so it contains $F\times F$. Thus $F$ is closed under binary joins and is directed. Scott closedness gives $s=\bigvee F\in F$, and lowerness yields $F=\dn s$. Uniqueness follows from antisymmetry, since the closure of a point $x$ in $\Sig P$ is $\dn x$.
\end{proof}

\begin{corollary}\label{cor:DCPOC-join-sober}
If $P\in\DCPOC$ has binary joins, then $\Sig P$ is sober. In particular, every complete lattice belonging to $\DCPOC$ has a sober Scott space.
\end{corollary}
\begin{proof}
Apply Proposition~\ref{prop:DCPOC-products} and Proposition~\ref{prop:join-sober-product}.
\end{proof}

The assumption on binary joins cannot simply be omitted. Johnstone's dcpo \cite{Johnstone} already has a countable complete test family.

\begin{example}\label{ex:Johnstone-CCTF}
Let
\[
 J=\N\times(\N\cup\{\infty\}),
\]
where $(a,b)\leq(c,d)$ if and only if either $a=c$ and $b\leq d$, or $d=\infty$ and $b\leq c$. Here every natural number is less than $\infty$. For each $m\in\N$, put
\[
 D_m=\{(m,n):n\in\N\}.
\]
Then $\{D_m:m\in\N\}$ is a complete test family on $J$, but $\Sig J$ is not sober.

To verify directed completeness and the test-family assertion, let $D\subseteq J$ be directed. If $D$ contains a maximal point $(m,\infty)$, that point is its greatest element. Otherwise $D$ lies in a single column: finite-height points in distinct columns have no finite-height common upper bound. If the heights in that column are bounded, $D$ has a greatest element. If they are unbounded, its supremum is $(m,\infty)$, and $D$ is cofinal in $D_m$. These observations show that $J$ is a dcpo and that the displayed countable family detects every failure of Scott openness. Thus $J\in\DCPOC$.

Every nonempty Scott-open set contains a finite-height point $(m,n)$, since any maximal point it contains is the supremum of its column test. Upperness then forces it to contain $(k,\infty)$ for every $k\geq n$. Consequently, any two nonempty Scott-open sets intersect, and $J$ is itself an irreducible closed subset. It is not the closure of a point, since $J$ has no greatest element. Hence $\Sig J$ is not sober.
\end{example}

Example~\ref{ex:Johnstone-CCTF} shows that the object class in our product criterion contains nonsober dcpos. Goubault-Larrecq and Jia proved that every continuous valuation on Johnstone's dcpo is point-continuous \cite{GoubaultJia}, so its Fubini property is also covered by the existing theory of point-continuous valuations \cite{JiaCommutative}. Here the example serves to illustrate membership in $\DCPOC$.

\section{Concluding remarks}\label{sec:concluding}
The finite Scott-product criterion leads to a full subcategory $\DCPOC$ on which all continuous valuations satisfy Fubini--Tonelli. This conclusion survives passage to the strictly larger category $\RetrC$, which contains every continuous lattice. The examples for $\DCPOC$ show how finite-product closure can coexist with failure of retract closure, cartesian closure and several limits and colimits. For reasons of length, we defer a systematic study of the properties and structure of $\RetrC$, including a comparison with $\DCPOC$, to a subsequent paper. The following questions indicate some directions for that comparison.

\begin{question}\label{ques:intrinsic-DCPOC}
Can membership in $\DCPOC$ be characterized by intrinsic order-theoretic or topological conditions, without choosing a product representation as in Definition~\ref{def:DCPOC}?
\end{question}

\begin{question}\label{ques:retract-closure}
Can $\RetrC$ be characterized intrinsically? Which function dcpos $[P\to Q]$ belong to this category when $P,Q\in\RetrC$? In particular, is $\RetrC$ cartesian closed?
\end{question}

\begin{question}\label{ques:valuation-closed-class}
Is there a full subcategory $\mathcal E$ of $\mathbf{DCPO}$ containing $\DCPOC$, closed under finite products and the continuous subprobability valuation functor, such that
\[
 \Sc(P\times Q)=\Sc(P)\times\Sc(Q)
 ~(P,Q\in\mathcal E)?
\]
\end{question}

An affirmative answer to Question~\ref{ques:valuation-closed-class} would retain the Fubini property while also allowing the valuation functor to act within the category. Proposition~\ref{prop:DCPOC-retract-products} establishes the product-topology requirement for $\RetrC$; closure of that category under the valuation functor is not established here.

\section*{Funding}
This research was supported by the National Natural Science Foundation of China (Grant Nos.~12471070 and~12071199).

\section*{Data availability}
No datasets were generated or analyzed in this study.

\section*{Declaration of generative AI and AI-assisted technologies in the manuscript preparation process}
During the preparation of this work, the author used ChatGPT (OpenAI) to assist with the organization and English presentation of the manuscript, literature checking, and the discussion and checking of mathematical arguments. The author is responsible for verifying all mathematical claims and references and takes full responsibility for the content of the manuscript.

\end{document}